\documentclass[11pt]{article}
\usepackage[T1]{fontenc}
\usepackage{lmodern}
\usepackage{amsmath,amssymb,amsthm,mathtools}
\usepackage[margin=1in]{geometry}
\usepackage{microtype,booktabs,enumitem}
\usepackage[colorlinks=true,linkcolor=blue,citecolor=blue,urlcolor=blue]{hyperref}
\hypersetup{pdftitle={Fixed-period simultaneous splitting over iterated Laurent series fields},pdfauthor={Marina Palaisti}}
\setlist[enumerate]{itemsep=3pt,topsep=4pt}
\newtheorem{theorem}{Theorem}[section]
\newtheorem{proposition}[theorem]{Proposition}
\newtheorem{lemma}[theorem]{Lemma}
\newtheorem{corollary}[theorem]{Corollary}
\theoremstyle{definition}
\newtheorem{definition}[theorem]{Definition}
\newtheorem{example}[theorem]{Example}
\theoremstyle{remark}
\newtheorem{remark}[theorem]{Remark}
\DeclareMathOperator{\Br}{Br}

\DeclareMathOperator{\Hom}{Hom}
\DeclareMathOperator{\GL}{GL}
\DeclareMathOperator{\Alt}{Alt}

\DeclareMathOperator{\ind}{ind}

\DeclareMathOperator{\res}{res}

\newcommand{\Fp}{\mathbb F_p}
\newcommand{\Zp}{\mathbb Z_p}
\newcommand{\Zhat}{\widehat{\mathbb Z}}
\newcommand{\wedgepow}[1]{\bigwedge^{#1}}
\newcommand{\sind}{\operatorname{sind}}

\title{Fixed-period simultaneous splitting over iterated Laurent series fields}
\author{Marina Palaisti}
\date{ }
\begin{document}
\maketitle

\begin{abstract}
Let $F=k((t_1))\cdots((t_r))$, where $k$ is algebraically closed of characteristic zero, and let $p$ be a prime. For $2\le d\le r$ and $e\ge1$, we compute the smallest degree of an extension that kills all of $H^d(F,\mathbb Z/p^e)$: it is $p^{e+(r-d)\lceil e/d\rceil}$. We describe every extension attaining this degree through its elementary divisors and give an enumeration formula. In degree two the exponent is $r\lfloor e/2\rfloor+(r-1)(e\bmod2)$. For $r\ge3$, the optimal extension is unique when $e$ is even, whereas there are $(p^r-1)/(p-1)$ optimal extensions when $e$ is odd. We characterize finite families having exactly the same finite splitting extensions as the full cohomology group by a condition on decomposable exterior vectors modulo $p$. In the Brauer group, exactly $r$ classes are necessary and sufficient for this property when $r\ge3$. The construction uses the finite-field alternating forms of Gow and Quinlan. We also construct detecting families in every degree by Moore determinants and give explicit four-class Brauer examples for all primes.
\end{abstract}

\smallskip
{\small\textbf{2020 Mathematics Subject Classification.} Primary 16K50; Secondary 12G05, 11R34, 15A63.}

\section{Introduction}

Simultaneous splitting asks for a single finite extension over which every class in a finite family becomes trivial. The minimum degree of such an extension measures how the splitting requirements of the individual classes interact. For a finite subset $\mathcal A\subseteq\Br(F)$, put \[\sind_F(\mathcal A)= \min\{[L:F]:L/F\text{ finite and } \res_{L/F}(\alpha)=0\text{ for every }\alpha\in\mathcal A\}.\]
Gosavi studied this minimum in the generalized period-index problem \cite{Gosavi}. Chapman and McKinnie introduced Brauer dimensions with a prescribed number of classes and computed the asymptotic Brauer $p$-dimension of iterated Laurent series fields over algebraically closed fields of characteristic different from $p$ \cite{CM}. Their result gives the value $r-1$, and its proof determines the minimum degree $p^{r-1}$ needed to split the entire $p$-torsion Brauer group. Common splitting fields for symbols of prime-power degree also occur in the work of Chapman, Florence, and McKinnie \cite{CFM}. For higher Galois cohomology, Harbater, Hartmann, and Krashen established simultaneous splitting bounds over semiglobal fields \cite{HHK}.

Symbol presentations provide a related perspective on the splitting of individual classes. The Merkurjev--Suslin theorem expresses torsion Brauer classes as sums of symbols over fields containing the required roots of unity \cite{MS,GS}. Matzri obtained bounds for the number of symbols needed in such presentations over fields containing a $C_m$ field \cite{Matzri}. These results provide background for comparing individual splitting degrees with the degree required to split a finite family.

We study the dependence on the exact coefficient exponent $e$ over
\begin{equation}\label{eq:field}
 F=F_r=k((t_1))\cdots((t_r)),\;\; \operatorname{char}(k)=0,
 \;\; k\text{ algebraically closed}.
\end{equation}
Throughout, $p$ is any prime, including $2$. Compatible roots of unity in $k$ identify the relevant Tate twists with constant coefficients. For a finite family in a fixed Galois cohomology group, we use $\sind_F$ with the same definition: it is the minimum degree of a finite extension on which every member of the family restricts to zero.  Write $R_e=\mathbb Z/p^e\mathbb Z$ and
\[ \mathcal H_{r,d,e}=H^d(F,R_e),\;\; D_{r,d}(e)=\sind_F(\mathcal H_{r,d,e}).\]
These groups are finite, so the whole group is itself a finite splitting problem. Our fixed-exponent calculation is
\begin{equation}\label{eq:introdegree}
 D_{r,d}(e)=p^{\delta_{r,d}(e)},\;\;
 \delta_{r,d}(e)=e+(r-d)\Big\lceil\frac ed\Big\rceil,
 \;\; 2\le d\le r.
\end{equation}
In particular,
\begin{equation}\label{eq:introbrauer}
 \delta_{r,2}(e)=r\Big\lfloor\frac e2\Big\rfloor
 +(r-1)(e\bmod2).
\end{equation}
The dependence on $e$ reflects how a finite extension distributes $p$-power divisibility among the parameter directions. In bases adapted to its splitting lattice, restriction in degree one introduces factors $p^{a_1},\ldots,p^{a_r}$, with $a_1\le\cdots\le a_r$. A degree-$d$ cup product accumulates the factors belonging to its $d$ directions. Splitting the whole cohomology group therefore requires enough divisibility even among the $d$ least-divisible directions.

For example, over a field with three parameters, the classes $(t_1,t_2)_p$, $(t_1,t_3)_p$, and $(t_2,t_3)_p$ each have index $p$, while their common splitting minimum is $p^2$. The interaction between their splitting conditions already appears at prime period. In degree two, this recovers the full-group splitting degree underlying Chapman and McKinnie's calculation \cite{CM}; formula~\eqref{eq:introdegree} determines its dependence on every prime-power exponent and extends the calculation to higher cohomological degrees.

The optimal fields can be determined as well. For $r\ge3$, the full $p^{2h}$-torsion Brauer group has a unique splitting extension of minimum degree, corresponding to the lattice $p^h\Zp^r$. For period $p^{2h+1}$, the optimal lattices are
\[ p^h\pi^{-1}(\ell),\;\;
\ell\in\mathbb P(\Fp^r),\;\; \pi:\Zp^r\longrightarrow\Fp^r.\]
Thus there are exactly $(p^r-1)/(p-1)$ optimal fields. In general cohomological degree, we give the elementary-divisor types and a finite formula counting all optimal fields.

A second question asks how many classes are needed to determine the finite splitting extensions of the whole cohomology group. We call a finite family \emph{detecting} if a finite extension splits that family precisely when it splits every class in $\mathcal H_{r,d,e}$. Theorem~\ref{thm:detect} characterizes this property by the absence of a common zero of the reduced coefficient forms on nonzero decomposable $d$-vectors. In degree two, combining this criterion with Gow and Quinlan's finite-field theorem \cite[Corollary~8]{GQ06} shows that the least size of a detecting family is exactly $r$ for $r\ge3$. The finite-field cardinality is due to Gow and Quinlan; the detection criterion identifies its consequence for all finite splitting extensions at every prime-power exponent. For odd exponents, Theorem~\ref{thm:oddextremal} further shows that a family attains the full-group minimum degree if and only if it is detecting. Thus $r$ is also the least number of classes attaining that minimum at odd exponents. In every cohomological degree, Moore determinants yield detecting families with at most $r$ members.

The proofs use the classical tame description of the Galois group of \eqref{eq:field} and the exterior-algebra calculation of its cohomology. We present these prerequisites in Section~\ref{sec:lattices}. The exact fixed-period minimum and the enumeration of optimal fields appear in Section~\ref{sec:full}. Section~\ref{sec:detectors} treats detecting families, and Section~\ref{sec:brauer} specializes the results to the Brauer group. Section~\ref{sec:examples} gives explicit examples and the single-class comparison.

\section{Galois cohomology and splitting lattices}\label{sec:lattices}

\subsection{The classical exterior-algebra description}

Fix a separable closure of $F$, compatible systems of roots of the parameters, and compatible primitive roots of unity. The classical tame Galois description gives
\begin{equation}\label{eq:galois}
 G_F\simeq\Zhat^r,\;\; G_F(p)\simeq\Zp^r.
\end{equation}
Here the factor indexed by $i$ acts on roots of $t_i$. We recall why the characteristic-zero hypothesis yields this description. For a complete discretely valued field $K((t))$ with residue characteristic zero, inertia is procyclic. The coefficient field gives a section of the map to $G_K$, and conjugation on inertia is the cyclotomic action. Every intermediate coefficient field in \eqref{eq:field} contains all roots of unity, so that action is trivial. Starting with $G_k=1$ and applying this description successively gives \eqref{eq:galois}. For the cohomology of complete discretely valued fields and the residue sequences with finite coefficients, see \cite[\S\S~6.3 and~6.8]{GS}; see also \cite{Serre}.

In particular, every finite extension of $F$ is Galois and abelian. An open subgroup $J\subseteq G_F$ decomposes as the product of its open subgroups $J_q\subseteq\mathbb Z_q^r$ over the primes $q$. Indeed, its finite quotient is abelian and is the product of its primary components. For a finite extension $L/F$, let
\[ \Lambda_L=J_p\subseteq\Zp^r.\]
Then $[\Zp^r:\Lambda_L]$ is the $p$-part of $[L:F]$.

\begin{proposition}\label{prop:exterior}
Let $T=\Zp^r$. Cup product identifies
\begin{equation}\label{eq:exterior}
 H^d(F,R_e)\simeq\wedgepow d\Hom_{\mathrm{cont}}(T,R_e)
 \simeq\Hom_{R_e}\bigl(\wedgepow d(T/p^eT),R_e\bigr).
\end{equation}
The Kummer classes of $t_1,\ldots,t_r$ form a basis in degree one. Under \eqref{eq:exterior}, restriction to a finite extension $L/F$ is restriction of alternating forms from $T$ to $\Lambda_L$.
\end{proposition}

\begin{proof}
The factors of $G_F$ away from $p$ have vanishing positive-degree cohomology with $p$-primary coefficients. Their degree-zero cohomology is $R_e$, so inflation reduces the calculation to $T$. A procyclic factor $\Zp$ has $H^0=R_e$, $H^1=R_e$, and $H^j=0$ for $j\ge2$. Tensoring the standard two-term resolutions of the procyclic factors gives the free Koszul resolution for $T$. Applying $\Hom(-,R_e)$ makes its differential zero, and its diagonal gives the exterior cup product on the $r$ degree-one generators. Equivalently, this is the iterated product calculation, whose graded pieces are free $R_e$-modules. The square of each generator is zero because it is pulled back from a procyclic factor with zero $H^2$; this also applies when $p=2$. Naturality of cup product gives the restriction assertion. Finally, the chosen parameter-root coordinates identify the Kummer class of $t_i$ with the $i$-th coordinate character.
\end{proof}

For degree two, Kummer theory and Hilbert's theorem~90 identify $H^2(F,\mu_{p^e})$ with $\Br(F)[p^e]$. The chosen root of unity identifies the tensor of two degree-one Kummer classes with a class in this Brauer group. We use additive notation
\begin{equation}\label{eq:symbols}
 \beta_{ij}^{(e)}=(t_i,t_j)_{p^e},\;\;
 \alpha=\sum_{i<j}b_{ij}\beta_{ij}^{(e)},\;\; b_{ij}\in R_e.
\end{equation}
The symbol algebra $(a,b)_n$ has generators $X,Y$ with $X^n=a$, $Y^n=b$, and $YX=\zeta_nXY$. Its Brauer class is the corresponding cup product. The alternating matrix $B=(b_{ij})$ has $b_{ji}=-b_{ij}$ and diagonal zero.

\subsection{The lattice criterion and the complete degree spectrum}

The exterior-algebra description translates a common splitting problem into a common vanishing condition on a lattice. For a finite family $\mathcal A\subseteq\mathcal H_{r,d,e}$, write $B_\alpha$ for the alternating $d$-linear coefficient form of $\alpha\in\mathcal A$, with values in $R_e$. The same lattice must make every $B_\alpha$ vanish, and its index records the $p$-part of the extension degree. Thus the minimum splitting degree is obtained by finding a lattice of smallest index satisfying all these conditions.

\begin{theorem}\label{thm:lattice}
A finite extension $L/F$ splits $\mathcal A$ if and only if
\begin{equation}\label{eq:latticecondition}
 B_\alpha(\lambda_1,\ldots,\lambda_d)=0
 \;\;\text{for all }\alpha\in\mathcal A
 \text{ and }\lambda_1,\ldots,\lambda_d\in\Lambda_L.
\end{equation}
Consequently,
\begin{equation}\label{eq:minlattice}
 \sind_F(\mathcal A)=p^{m(\mathcal A)},\;\;
 m(\mathcal A)=\min_\Lambda
 \{\log_p[T:\Lambda]: B_\alpha|_{\Lambda^d}=0\text{ for all }\alpha\in\mathcal A\},
\end{equation}
where $\Lambda$ runs through finite-index $\Zp$-sublattices of $T$.
The degrees of all finite splitting extensions are exactly
\begin{equation}\label{eq:spectrum}
 \{p^{m(\mathcal A)}n:n\ge1\}.
\end{equation}
In degree two, with a lattice-basis matrix $P$, condition \eqref{eq:latticecondition} is
\[ P^{\mathsf T}B_\alpha P\equiv0\pmod{p^e} \;\;(\alpha\in\mathcal A).\]
\end{theorem}

\begin{proof}
The first assertion is Proposition~\ref{prop:exterior}. Each lattice $\Lambda$ is the $p$-component of the subgroup
\[ \Lambda\times\prod_{q\ne p}\mathbb Z_q^r\subseteq G_F,\]
which corresponds to an extension of degree $[T:\Lambda]$. The minimum exists because $p^eT$ satisfies \eqref{eq:latticecondition}. If $L$ splits the family, its $p$-component is a splitting lattice, hence $p^{m(\mathcal A)}$ divides $[L:F]$. A minimizing lattice gives an extension of degree exactly $p^{m(\mathcal A)}$, establishing \eqref{eq:minlattice}.

The Galois group of that extension is again an open subgroup of $\Zhat^r$, and is isomorphic to $\Zhat^r$. It therefore has an extension of every positive integer degree $n$. Taking such an extension preserves splitting and gives degree $p^{m(\mathcal A)}n$ over $F$. This proves \eqref{eq:spectrum}. The matrix formula is the degree-two expression of restriction to a lattice basis.
\end{proof}

\begin{corollary}\label{cor:gcd}
For every finite cohomology family over $F$, the minimum and the greatest common divisor of the degrees of its finite splitting extensions are equal.
\end{corollary}
\begin{proof}
Both are $p^{m(\mathcal A)}$ by \eqref{eq:spectrum}.
\end{proof}

This equality uses the Galois structure of \eqref{eq:field}. Gosavi's discussion of the general minimum-versus-greatest-common-divisor question \cite{Gosavi} provides the broader context for Corollary~\ref{cor:gcd}.

\section{The full cohomology group and its optimal fields}\label{sec:full}

Requiring an extension to split every class makes the vanishing condition invariant under changes of basis. Every alternating $d$-form must vanish on the extension lattice, so its elementary divisors contain all the information needed for this calculation. Each elementary-divisor exponent measures divisibility in one direction, and exterior products add the exponents of the directions they involve.

Let $0\le a_1\le\cdots\le a_r$ be the elementary-divisor exponents of a lattice $\Lambda\subseteq T$. Thus, for some $\Zp$-basis $v_1,\ldots,v_r$ of $T$,
\begin{equation}\label{eq:smith}
 \Lambda=\bigoplus_{i=1}^r p^{a_i}\Zp v_i,
 \;\; [T:\Lambda]=p^{a_1+\cdots+a_r}.
\end{equation}

\begin{lemma}\label{lem:fullsmith}
A lattice $\Lambda$ splits every class in $\mathcal H_{r,d,e}$ if and only if
\begin{equation}\label{eq:sumcondition}
 a_1+\cdots+a_d\ge e.
\end{equation}
\end{lemma}
\begin{proof}
A basis of $\wedgepow d\Lambda$ consists of the vectors
\[ p^{a_{i_1}+\cdots+a_{i_d}}v_{i_1}\wedge\cdots\wedge v_{i_d}, \;\; i_1<\cdots<i_d.\]
Every alternating $d$-form modulo $p^e$ vanishes on these vectors exactly when each exponent sum is at least $e$. The smallest sum is the sum of the first $d$ exponents. Equivalently, the condition is $\wedgepow d\Lambda\subseteq p^e\wedgepow dT$.
\end{proof}

\begin{theorem}\label{thm:degree}
For $2\le d\le r$ and $e\ge1$,
\begin{equation}\label{eq:degree}
 D_{r,d}(e)=p^{e+(r-d)\lceil e/d\rceil}.
\end{equation}
This is also the largest value of $\sind_F(\mathcal A)$ among finite families $\mathcal A\subseteq\mathcal H_{r,d,e}$. Every such family has a splitting extension whose degree divides the right side of \eqref{eq:degree}. The same conclusions hold over every finite extension of $F$.
\end{theorem}
\begin{proof}
Set $c=\lceil e/d\rceil$. If a lattice splits the whole group, Lemma~\ref{lem:fullsmith} gives
\[ a_d\ge c,\;\; \sum_{i=1}^r a_i\ge e+(r-d)a_d\ge e+(r-d)c.\]
Choose $d$ nonnegative exponents with sum $e$ and largest exponent $c$, and take all remaining exponents to be $c$. Such a choice exists: writing $e=dh+s$ with $0\le s<d$, take the first $d$ exponents to be $d-s$ copies of $h$ and $s$ copies of $h+1$; if $s=0$, they are all $h$. This lattice splits the full group and attains the lower bound.

Since the full group is finite, it is an allowed family and attains the largest minimum. Its optimal field splits every subfamily. Theorem~\ref{thm:lattice} then shows that each subfamily minimum is a power of $p$ dividing \eqref{eq:degree}. An open subgroup of $G_F$ has the same abstract form $\Zhat^r$, so the argument applies unchanged over every finite extension.
\end{proof}

\begin{theorem}\label{thm:types}
Suppose $r>d$, and put $c=\lceil e/d\rceil$. An extension of minimum degree splitting $\mathcal H_{r,d,e}$ has $p$-power degree. Its lattice exponents satisfy exactly
\begin{equation}\label{eq:optimaltypes}
 0\le a_1\le\cdots\le a_d=c,
 \;\; \sum_{i=1}^d a_i=e,
 \;\; a_{d+1}=\cdots=a_r=c.
\end{equation}
Every lattice of one of these types gives an optimal field. If $r=d$, the optimal types are all nondecreasing nonnegative sequences with $\sum_{i=1}^r a_i=e$.
\end{theorem}

\begin{proof}
For $r>d$, equality in both inequalities in the proof of Theorem~\ref{thm:degree} forces $a_d=c$, equality in the first-$d$ sum, and equality in each tail inequality $a_i\ge a_d$. Conversely, \eqref{eq:optimaltypes} makes Lemma~\ref{lem:fullsmith} hold and gives the required index. If $r=d$, the index exponent is the same sum that occurs in the splitting condition, so equality is exactly $\sum a_i=e$. A prime-to-$p$ factor in the extension degree would increase it without changing the splitting condition, so an optimal extension has $p$-power degree.
\end{proof}

The distinction between $d=r$ and $d<r$ is visible in these equality cases. In top degree, splitting is controlled by the determinant, and the total exponent $e$ may be distributed among the directions in several ways. When $d<r$, the remaining directions contribute to the index as well, which constrains the optimal distribution. The minimum degree can consequently be attained by several elementary-divisor types, each of which may contain many distinct lattices.

\subsection{Enumeration}

For $0\le j\le n$, write
\[ {n\brack j}_p=\prod_{i=0}^{j-1}\frac{p^{n-i}-1}{p^{j-i}-1}.\]
This is the number of $j$-dimensional subspaces of $\Fp^n$. If the distinct entries of an elementary-divisor sequence $a$ have multiplicities $m_1,\ldots,m_s$, write ${r\brack m_1,\ldots,m_s}_p$ for the Gaussian multinomial, or equivalently the number of flags with those successive dimensions.

\begin{proposition}\label{prop:count}
The number of sublattices of $T$ with elementary-divisor exponents $a_1\le\cdots\le a_r$ is
\begin{equation}\label{eq:count}
 N_p(a)=p^{\sum_{i<j}\max\{a_j-a_i-1,0\}}
 {r\brack m_1,\ldots,m_s}_p.
\end{equation}
The number of optimal splitting fields of $\mathcal H_{r,d,e}$ is the sum of \eqref{eq:count} over the sequences in Theorem~\ref{thm:types}.
\end{proposition}
\begin{proof}
The group $\GL_r(\Zp)$ acts transitively on lattices of type $a$. The stabilizer of the diagonal lattice consists of matrices $g$ for which
\[ g_{ij}\in p^{\max\{a_i-a_j,0\}}\Zp.\]
Modulo $p$, these matrices form the parabolic subgroup preserving the flag associated with equal-exponent blocks. Its index is the Gaussian multinomial. Whenever $a_i>a_j$, there are $a_i-a_j-1$ additional zero digits required beyond the first digit. These entry conditions are independent in the kernel of reduction modulo $p$; counting modulo $p^M$ for $M>\max_i a_i$ gives the displayed power of $p$. This proves the orbit formula. Finite $p$-power extensions correspond bijectively to these sublattices by Galois correspondence. All are normal because $G_F$ is abelian.
\end{proof}

\begin{corollary}\label{cor:primefields}
For $e=1$, the full degree-$d$ cohomology group has exactly
\[ {r\brack d-1}_p\]
optimal splitting fields, each of degree $p^{r-d+1}$. Their lattices are the inverse images of the $(d-1)$-dimensional subspaces of $T/pT$.
\end{corollary}
\begin{proof}
The optimal exponents are $d-1$ zeros and $r-d+1$ ones. This description also applies when $r=d$. The lattice is therefore determined by its image modulo $p$, of dimension $d-1$.
\end{proof}

\begin{example}
For $r=5$, $d=3$, and $e=4$, the minimum degree is $p^8$. There are two optimal types,
\[ (0,2,2,2,2)\;\;\text{and}\;\;(1,1,2,2,2).\]
The number of optimal fields is consequently
\[p^4{5\brack1}_p+{5\brack2}_p.\]
This illustrates how several elementary-divisor types can occur in higher degree.
\end{example}

\section{Finite families with the full splitting behavior}\label{sec:detectors}

The full cohomology group gives the largest simultaneous splitting minimum, but its additive generators may contain more information than is needed to recognize its splitting fields. This raises a stronger question than determining the minimum degree: how small can a family be while retaining the entire collection of finite splitting extensions? Such a family would provide a finite test for full-group splitting.

\begin{definition}
A finite family $\mathcal A\subseteq\mathcal H_{r,d,e}$ is \emph{detecting} if, for every finite extension $L/F$,
\[\res_{L/F}(\mathcal A)=0 \;\;\Longleftrightarrow\;\; \res_{L/F}(\mathcal H_{r,d,e})=0.\]
Let $V=T/pT$. Reduce the coefficient forms of $\mathcal A$ modulo $p$, and let
\[S(\mathcal A)\subseteq\Hom_{\Fp}(\wedgepow dV,\Fp)\]
be their $\Fp$-linear span. Its annihilator is
\[S(\mathcal A)^\perp= \{z\in\wedgepow dV:B(z)=0\text{ for every }B\in S(\mathcal A)\}.\]
\end{definition}

Coefficient reduction is intrinsic: it is the map $H^d(F,R_e)\to H^d(F,\Fp)$ induced by reduction of coefficients. In degree two it agrees, under our compatible identifications, with $\alpha\mapsto p^{e-1}\alpha$ from $\Br(F)[p^e]$ to $\Br(F)[p]$.

\begin{theorem}\label{thm:detect}
A finite family $\mathcal A\subseteq\mathcal H_{r,d,e}$ is detecting if and only if $S(\mathcal A)^\perp$ contains no nonzero decomposable $d$-vector. Equivalently, there is no $d$-dimensional subspace $U\subseteq V$ on which every form in $S(\mathcal A)$ vanishes.
\end{theorem}

\begin{proof}
Assume the stated condition. Write a splitting lattice as in \eqref{eq:smith}. The reductions of $v_1,\ldots,v_d$ are independent in $V$. Hence some $B_\alpha$ takes a nonzero value modulo $p$ on $v_1\wedge\cdots\wedge v_d$. Its value in $R_e$ is a unit. Condition \eqref{eq:latticecondition} therefore forces $a_1+\cdots+a_d\ge e$. Lemma~\ref{lem:fullsmith} implies that this lattice splits the full group. The converse implication in the definition of detecting is automatic.

For the reverse direction, suppose a $d$-plane $U$ is annihilated by every reduced form. Lift a basis of $U$ to $v_1,\ldots,v_d$ and complete it to a $\Zp$-basis of $T$. Use the lattice exponents
\[ a_1=\cdots=a_{d-1}=0,\;\; a_d=e-1, \;\; a_{d+1}=\cdots=a_r=e.\]
On the first $d$ basis vectors every $B_\alpha$ is divisible by $p$, so scaling by $p^{e-1}$ makes it zero modulo $p^e$. Every other $d$-tuple of lattice basis vectors has a factor $p^e$. Thus the lattice splits $\mathcal A$. Its first-$d$ exponent sum is $e-1$, so it fails to split the full group. The family is therefore not detecting.
\end{proof}

Theorem~\ref{thm:detect} identifies the residue data that determine detection. Once a system of forms over $\Fp$ satisfies the criterion, every lift of its coefficients to $R_e$ gives a detecting family at that exponent. A single finite-field construction therefore supplies families with the full splitting behavior at every prime-power period.

The geometric condition is that the common annihilator avoid the decomposable vectors representing $d$ independent directions. Gow and Quinlan studied this condition in degree two through common isotropic subspaces \cite{GQ06}. Higher-degree versions belong to the multilinear isotropy problems considered in \cite{CXY}.

\subsection{Moore determinant constructions}

One way to obtain several forms with no common zero is to combine them into a single alternating map with values in $\mathbb F_{p^r}$. A nonzero value of this map guarantees that at least one of its scalar coordinates is nonzero. The Moore determinant supplies such a map: it detects linear independence over $\Fp$.

\begin{lemma}\label{lem:moore}
Let $E=\mathbb F_{p^r}$, and let $1\le d\le r$. The map
\begin{equation}\label{eq:moore}
 M_d(x_1,\ldots,x_d)= \det\bigl(x_j^{p^{i-1}}\bigr)_{1\le i,j\le d}
\end{equation}
is alternating and $\Fp$-multilinear. It vanishes exactly when $x_1,\ldots,x_d$ are $\Fp$-linearly dependent.
\end{lemma}

\begin{proof}
Multilinearity and alternation follow from the determinant and the $\Fp$-linearity of Frobenius. Linear dependence makes the columns dependent. Conversely, if the determinant is zero, there is a nonzero polynomial
\[P(X)=c_0X+c_1X^p+\cdots+c_{d-1}X^{p^{d-1}},\;\; c_i\in E,\]
vanishing on all $x_j$. Its zero set is an $\Fp$-subspace. If the $x_j$ were independent, that zero set would contain their $p^d$-element span. This contradicts the degree bound $\deg P\le p^{d-1}$. The determinant criterion is classical; see \cite{LN}.
\end{proof}

\begin{corollary}\label{cor:moorefamilies}
For every $2\le d\le r$ and every $e\ge1$, the group $\mathcal H_{r,d,e}$ has a detecting family of at most $r$ classes.
\end{corollary}

\begin{proof}
Identify $V$ with $E=\mathbb F_{p^r}$ as an $\Fp$-vector space. Expand $M_d$ in an $\Fp$-basis of $E$ to obtain $r$ scalar alternating $d$-forms. They have no common zero on an independent $d$-tuple by Lemma~\ref{lem:moore}. Choose alternating coefficient lifts to $R_e$ and convert them to cohomology classes using \eqref{eq:exterior}. Theorem~\ref{thm:detect} proves the assertion. Zero or redundant coordinate forms may be omitted.
\end{proof}

The corollary gives an explicit construction: choose a basis $u_1,\ldots,u_r$ of $E$, evaluate \eqref{eq:moore} on the basis $d$-tuples, and take their coordinates. The resulting coefficients give the classes as sums of parameter symbols. The construction is compatible with every prime-power exponent because the detection criterion depends only on reduction modulo $p$.

\section{Brauer families: sharp size and optimal fields}\label{sec:brauer}

In this section $d=2$ and $r\ge3$. Write
\[b_r(e)=r\Big\lfloor\frac e2\Big\rfloor+(r-1)(e\bmod2).\]
Theorem~\ref{thm:degree} gives the worst simultaneous splitting degree $p^{b_r(e)}$.

\subsection{The finite-field ingredient and its arithmetic consequence}

We recall the exact finite-field statement with its attribution and an elementary proof.

\begin{lemma}\cite[Corollary~8]{GQ06}]\label{lem:gq}
Let $V$ be an $r$-dimensional vector space over $\Fp$, with $r\ge3$. The least dimension of a subspace $S\subseteq\Alt(V)$ with no common totally isotropic $2$-plane is $r$.
\end{lemma}
\begin{proof}
Here is a proof of the special case used in the present paper. Put $m=\dim S$. For $0\ne v\in V$, the map \[V/\Fp v\longrightarrow S^*,\;\; w+\Fp v\longmapsto(B\mapsto B(v,w))\]
is injective if there is no common isotropic $2$-plane. Therefore $m\ge r-1$.

If $m=r-1$, the map is an isomorphism for every nonzero $v$. Its dual shows that no nonzero form in $S$ has a nonzero radical. If $r$ is odd, every alternating form has a radical, which is a contradiction. If $r=2n$ is even, $n\ge2$, the Pfaffian on $S$ is a homogeneous polynomial of degree $n$ in $2n-1$ variables. The Chevalley--Warning theorem gives a nonzero zero because $2n-1>n$; if the polynomial is identically zero the contradiction is immediate. Thus some nonzero form is degenerate, again a contradiction. This proves $m\ge r$.

For existence, identify $V$ with $E=\mathbb F_{p^r}$ and take the coordinate forms of
\[ M_2(x,y)=xy^p-x^py.\]
For $x\ne0$, this vanishes precisely when $(y/x)^p=y/x$, that is, when $y\in\Fp x$. Hence these at most $r$ forms have no common isotropic $2$-plane. The lower bound forces their span to have dimension $r$.
\end{proof}

The Frobenius and trace descriptions of these alternating forms also occur in Gow and Quinlan's Galois-extension construction \cite{GQ09}. Lemma~\ref{lem:gq} is the established linear-algebra input to the following arithmetic result.

\begin{theorem}\label{thm:small}
For every $e\ge1$, the least number of classes in a detecting family for $\Br(F)[p^e]$ is exactly $r$. One such family is obtained by lifting the $r$ coordinate forms of $xy^p-x^py$ from $\mathbb F_{p^r}$ to $R_e$.For each such family, its finite splitting fields are exactly the finite extensions that split the entire $p^e$-torsion Brauer group.
\end{theorem}

\begin{proof}
Theorem~\ref{thm:detect} identifies a detecting family with a reduced form space having no common isotropic $2$-plane. Lemma~\ref{lem:gq} gives the lower bound $r$ on the dimension of that space, and hence on the size of the family. The Frobenius construction realizes that dimension and supplies a detecting family through Theorem~\ref{thm:detect}.
\end{proof}

Thus $r$ classes retain the full splitting behavior of a group whose minimum number of $R_e$-module generators is $\binom r2$. For $r\ge4$, the subgroup generated by a detecting family can be proper. This shows how much of the additive structure can be omitted while preserving every splitting extension.

We can now compare detection with the numerical condition of attaining the largest splitting minimum. At odd exponents, a common isotropic plane modulo $p$ permits a strict reduction in the splitting degree. Consequently, a family can attain the full-group minimum only when every plane is detected. The following result makes this connection precise.

\begin{theorem}\label{thm:oddextremal}
Suppose $e=2h+1$. A finite family $\mathcal A\subseteq\Br(F)[p^e]$ satisfies
\[ \sind_F(\mathcal A)=p^{b_r(e)}\]
if and only if it is detecting. Consequently, the least size of a family attaining the worst simultaneous splitting degree is exactly $r$.
\end{theorem}

\begin{proof}
A detecting family has the same splitting fields as the full group and therefore the same minimum. Conversely, if the family is not detecting, Theorem~\ref{thm:detect} gives a common isotropic $2$-plane modulo $p$. Lift its basis to $v_1,v_2$ and complete to a basis of $T$. Take exponents
\[ a_1=a_2=h,\;\; a_3=\cdots=a_r=h+1.\]
The value of each form on $v_1,v_2$ is divisible by $p$, and the other basis pairs acquire at least $p^{2h+1}$. Thus this lattice splits the family and has index
\[ p^{2h+(r-2)(h+1)}=p^{b_r(e)-1}.\]
Its splitting minimum is strictly below the worst value. The cardinality assertion follows from Theorem~\ref{thm:small}.
\end{proof}

\begin{remark}
For $e=2h$ and even $r$, one nondegenerate alternating Brauer class already has index $p^{rh}=p^{b_r(e)}$; see Proposition~\ref{prop:index}. Thus the requirement of detecting every splitting field remains stronger than attaining the worst minimum degree at even exponents.
\end{remark}

\subsection{Complete classification of the optimal Brauer fields}

Parity also governs the geometry of the optimal fields. At exponent $2h$, optimality forces the same divisibility in every direction. At exponent $2h+1$, one direction carries exponent $h$ and the others carry exponent $h+1$. The freedom to choose this distinguished direction is measured by a line in $T/pT$, which accounts for the projective-space count below.

\begin{theorem}\label{thm:parityfields}
Let $\mathcal A$ be a detecting Brauer family, including the full group $\Br(F)[p^e]$.
\begin{enumerate}[label=\textup{(\roman*)}]
\item If $e=2h$, its unique splitting extension of minimum degree is
\[ F\bigl(t_1^{1/p^h},\ldots,t_r^{1/p^h}\bigr).\]
It has degree $p^{rh}$ and Galois group $(\mathbb Z/p^h)^r$.
\item If $e=2h+1$, its minimum degree is $p^{rh+r-1}$. Its optimal fields correspond bijectively to the lines $\ell\subseteq V$, through the lattices
\[\Lambda_\ell=p^h\pi^{-1}(\ell).\]
There are exactly $(p^r-1)/(p-1)$ such fields. Each has Galois group
\[\mathbb Z/p^h\ \times\ (\mathbb Z/p^{h+1})^{r-1},\]
where the first factor is trivial for $h=0$.
\end{enumerate}
\end{theorem}

\begin{proof}
It suffices to consider the full group, because detecting families have the same splitting fields. Since $r>2$, Theorem~\ref{thm:types} applies. If $e=2h$, it forces every exponent to equal $h$. The only lattice of this type is $p^hT$. Its Kummer field and quotient group are the ones displayed.

If $e=2h+1$, the only optimal sequence is $(h,h+1,\ldots,h+1)$. Such lattices lie between $p^{h+1}T$ and $p^hT$, and their images in $p^hT/p^{h+1}T$ are lines. This gives exactly the lattices $\Lambda_\ell$ and the stated count. Their elementary divisors give the quotient groups.
\end{proof}

The odd-exponent fields have a direct monomial description. Fix a line $\ell\subseteq V$, let $W=\ell^\perp\subseteq V^*$, and choose a basis $w_1,\ldots,w_{r-1}$ of $W$, completed by $w_r$. Lift these to row vectors $\widetilde w_j\in\mathbb Z^r$ whose determinant is prime to $p$, and put
\[a_j=t_1^{\widetilde w_{j1}}\cdots t_r^{\widetilde w_{jr}}.\]
The corresponding optimal field is
\begin{equation}\label{eq:monomialfield}
 E_\ell=F\bigl(a_1^{1/p^{h+1}},\ldots,a_{r-1}^{1/p^{h+1}},a_r^{1/p^h}\bigr).
\end{equation}
Indeed, the coordinate characters in $W$ impose divisibility by $p^{h+1}$, while the complementary character imposes divisibility by $p^h$. Their common kernel is $\Lambda_\ell$.

\section{Explicit examples and comparison with single classes}\label{sec:examples}

\subsection{The single-class calculation}

We recall the standard valuation calculation of the index to make the comparison with simultaneous splitting explicit. For the background on tensor products of symbol algebras and totally ramified valued division algebras, see \cite[\S\S~7.2 and~7.4]{TW}.

\begin{proposition}\label{prop:index}
Let $\alpha\in\Br(F)[p^e]$ have alternating coefficient matrix $B$. Over $R_e$, it has a normal form with nonzero blocks
\[p^{c_j}\begin{pmatrix}0&1\\-1&0\end{pmatrix}, \;\; 0\le c_j<e,\;\; 1\le j\le q,\]
and a zero block. Then
\begin{equation}\label{eq:index}
 \ind(\alpha)=p^{\sum_{j=1}^q(e-c_j)}.
\end{equation}
For $e=1$, if $B$ has rank $2q$, the symbol length of $\alpha$ is exactly $q$.
\end{proposition}
\begin{proof}
Choose a nonzero matrix entry of least $p$-adic valuation. A change of basis makes it the upper-right entry of a $2\times2$ block; elementary simultaneous row and column operations clear the other entries in those rows and columns. Repeating gives the alternating normal form over the principal ideal ring $R_e$.

Lift the basis change to integer exponent vectors with determinant prime to $p$, giving monomials $u_j,v_j$ with $p$-adically independent valuation vectors. Compatibility of symbols at different coefficient exponents expresses $\alpha$ as the sum of
\[(u_j,v_j)_{p^{e-c_j}},\;\; 1\le j\le q.\]
Consider the tensor product $D$ of these symbol algebras. Give $F$ its natural composed valuation with value group $\Gamma_F\simeq\mathbb Z^r$. In the standard tensor basis, assign a value to each root generator by dividing the valuation of its defining monomial by $p^{e-c_j}$. The resulting $\prod_j p^{2(e-c_j)}$ basis values belong to distinct cosets modulo $\Gamma_F$, because the defining valuation vectors are independent modulo $p$ and the lifted exponent matrix is invertible over $\Zp$.

Every nonzero linear combination therefore has a unique term of least value. The product of two such combinations has the product of their least terms as its unique least term, with nonzero coefficient. Thus $D$ has no zero divisors. Since it is finite dimensional, it is a division algebra. Its degree is $\prod_jp^{e-c_j}$, proving \eqref{eq:index}.

When $e=1$, normal form gives $q$ symbols. A single symbol has an alternating matrix of rank at most two, and the rank of a sum is at most the sum of the ranks. Hence fewer than $q$ symbols cannot give rank $2q$.
\end{proof}

Symbol length measures how many symbols are needed to represent an individual Brauer class. Matzri obtained bounds for this quantity over $C_m$ fields and fields containing them, and derived period-index bounds over $C_m$ fields \cite{Matzri}. Proposition~\ref{prop:index} gives an explicit calculation in the present setting; at prime period, the symbol length is half the rank of the coefficient form.

For a family, the relative positions of the forms also become relevant. Each class has its own splitting lattices, and a common splitting field must satisfy all their isotropy conditions simultaneously. The examples below make this interaction explicit by comparing the largest individual index with the common splitting minimum.

\subsection{Four classes over a rank-four field}

Put $r=4$, and abbreviate $\beta_{ij}^{(e)}$ to $\beta_{ij}$. The space $\wedgepow2V$ has dimension six, so four independent coefficient forms have a two-dimensional common annihilator. To construct a detecting family, we therefore seek a plane containing no nonzero decomposable vector.

In this dimension, decomposability is described by one quadratic equation. If $z\in\wedgepow2V$ has coordinates $z_{ij}$, its Pl\"ucker quadratic is
\begin{equation}\label{eq:plucker}
	Q(z)=z_{12}z_{34}-z_{13}z_{24}+z_{14}z_{23}.
\end{equation}
A nonzero vector $z$ is decomposable exactly when $Q(z)=0$, including in characteristic two. The construction consequently amounts to choosing a plane on which $Q$ has no nonzero zero. The following families realize this choice for odd primes and for $p=2$.

\begin{theorem}\label{thm:oddexample}
Let $p$ be odd, choose a nonsquare $\eta\in\Fp^\times$, and lift it to an integer prime to $p$. The four classes
\begin{equation}\label{eq:oddexample}
 \alpha_1=\beta_{12}-\beta_{34},\;\;
 \alpha_2=\eta\beta_{13}-\beta_{24},\;\;
 \alpha_3=\beta_{14},\;\;
 \alpha_4=\beta_{23}
\end{equation}
form a detecting family for $\Br(F)[p^e]$ for every $e\ge1$. Their simultaneous splitting minimum is
\[p^{4\lfloor e/2\rfloor+3(e\bmod2)}.\]
The first two classes have period $p^e$ and index $p^{2e}$, and the last two have period and index $p^e$.
\end{theorem}
\begin{proof}
The annihilator of the reduced coefficient forms is the plane
\[K=\Fp(e_1\wedge e_2+e_3\wedge e_4) +\Fp(e_1\wedge e_3+\eta e_2\wedge e_4).\]
On this plane \eqref{eq:plucker} becomes $x^2-\eta y^2$, which has no nonzero zero. Hence $K$ contains no nonzero decomposable vector. Theorem~\ref{thm:detect} gives detection, and Theorem~\ref{thm:degree} gives the simultaneous minimum. The first two matrices have unit Pfaffian and two unit alternating blocks. The last two have one unit block. Their periods follow from their unit coefficients, and their indices follow from Proposition~\ref{prop:index}.
\end{proof}

\begin{theorem}\label{thm:twoexample}
For $p=2$, the four classes
\begin{equation}\label{eq:twoexample}
 \alpha_1=\beta_{12}-\beta_{13}-\beta_{34},\;\;
 \alpha_2=\beta_{13}-\beta_{24},\;\;
 \alpha_3=\beta_{14},\;\;
 \alpha_4=\beta_{23}
\end{equation}
form a detecting family for every $e\ge1$. Their simultaneous minimum is
\[2^{4\lfloor e/2\rfloor+3(e\bmod2)}.\]
The first two classes have index $2^{2e}$, and the last two have index $2^e$. All four have period $2^e$.
\end{theorem}

\begin{proof}
Modulo two, the annihilator is spanned by
\[w_1=e_1\wedge e_2+e_3\wedge e_4,\;\; w_2=e_1\wedge e_2+e_1\wedge e_3+e_2\wedge e_4.\]
Direct substitution gives
\[ Q(xw_1+yw_2)=x^2+xy+y^2.\]
This quadratic is nonzero on all three nonzero vectors of $\mathbb F_2^2$. Detection and the minimum follow as above. The first two matrices have odd Pfaffian, and the last two are single unit blocks, giving the indices and periods.
\end{proof}

For odd $e$, both examples require a common splitting field whose degree is $p$ times the largest individual index. In particular, four period-$p$ classes have individual indices $p^2,p^2,p,p$ and common splitting minimum $p^3$. At $e=2$, the minimum is $p^4$ and the unique optimal field is obtained by adjoining $p$-th roots of all four parameters. At $e=3$, the common minimum is $p^7$, and the optimal fields are the $p^3+p^2+p+1$ fields indexed by lines in $\Fp^4$.

\begin{center}
\begin{tabular}{cccc}
\toprule
$e$ & Full simultaneous minimum ($r=4$) & Largest individual index & Optimal-field count\\
\midrule
$1$ & $p^3$ & $p^2$ & $p^3+p^2+p+1$\\
$2$ & $p^4$ & $p^4$ & $1$\\
$3$ & $p^7$ & $p^6$ & $p^3+p^2+p+1$\\
$4$ & $p^8$ & $p^8$ & $1$\\
\bottomrule
\end{tabular}
\end{center}

\subsection{Three parameters and the degree of cohomology}

For $r=3$, the coordinate classes $\beta_{12},\beta_{13},\beta_{23}$ already form a detecting family. Each has index $p^e$, whereas their common minimum is
\[p^{3\lfloor e/2\rfloor+2(e\bmod2)}.\]
Thus the simultaneous cost can grow relative to each individual cost even when the individual algebras are symbols.

The general formula also shows the effect of cohomological degree. At prime period, splitting every class in $H^d(F,\Fp)$ requires degree $p^{r-d+1}$. At fixed $r,d$ and increasing $e$,
\begin{equation}\label{eq:asymptotic}
 \lim_{e\to\infty}\frac{\log_pD_{r,d}(e)}e=\frac rd.
\end{equation}
The limiting slope $r/d$ reflects the distribution of divisibility among the parameter directions: each degree-$d$ cup product combines $d$ of them. The residue of $e$ modulo $d$ contributes a bounded periodic correction to the exponent $(r/d)e$.

In degree two, this also explains the relation with Chapman and McKinnie's uniform exponent $r-1$ \cite{CM}. At prime period, the minimum already requires degree $p^{r-1}$, while at large coefficient exponents the normalized exponent approaches $r/2$. The exact fixed-exponent formula describes both regimes and the parity dependence between them.

\section{Further questions}
The lattice description also gives a finite way to determine the splitting minimum for a specified family. The vanishing conditions depend only on the image of a lattice in $T/p^eT$: enlarging a splitting lattice $\Lambda$ to $\Lambda+p^eT$ preserves splitting without increasing its index. We may therefore work entirely in the finite module  $T/p^eT\simeq(\mathbb Z/p^e)^r$ and seek a submodule of largest order on which all the coefficient forms vanish. In degree two, this amounts to testing $P^{\mathsf T}B_\alpha P\equiv0\pmod{p^e}$ for every class in the family. This finite search captures how the splitting minimum depends on the particular forms involved.

In higher degree, the detection criterion leads to a geometric question over $\Fp$. By Theorem~\ref{thm:detect}, the least size of a detecting family is the least codimension of a subspace of $\wedgepow d\Fp^r$ containing no nonzero decomposable vector. The Moore construction gives the upper bound $r$. For a lower bound, fix $d-1$ independent vectors. Evaluation on these vectors must distinguish every remaining direction modulo their span, since otherwise the family would vanish on an independent $d$-tuple. This gives the
lower bound $r-d+1$. 

The cases near top degree illustrate how strongly the answer can depend on $d$. When $d=r$, one nonzero top-degree class is sufficient. When $d=r-1$, every nonzero exterior vector is decomposable, so the common annihilator must be zero; exactly $r$ independent coefficient forms are then required. Determining the least size in the intermediate degrees leads to finite-field multilinear isotropy problems related to \cite{CXY}.

A related question concerns families that attain the largest splitting minimum. At odd exponents, Theorem~\ref{thm:oddextremal} identifies these families precisely with the detecting families. It remains to determine the least number of classes attaining $D_{r,2}(e)$ when $e$ is even and $r$ is odd. Detecting families give the upper bound $r$. The lattice formulation suggests approaching this question through common isotropic flags and their lifts modulo successive powers of $p$.

The assumption that the residue field is algebraically closed makes the splitting conditions depend entirely on the parameter directions. Over residue fields with nontrivial Galois cohomology, unramified classes and mixed cup products also enter the calculation. The splitting problem would then reflect both the arithmetic of the residue field and the divisibility introduced by ramification. Extending the fixed-period calculation to this setting would clarify how these contributions interact and connect the results with the symbol-length and simultaneous-splitting bounds in \cite{Matzri,Gosavi,HHK}.

\end{document}